\documentclass[12pt,reqno]{amsart}
\usepackage[centering,scale=0.82]{geometry}
\IfFileExists{ccfonts.sty}{\usepackage[boldsans]{ccfonts}}{\usepackage{lmodern}}

\usepackage[T1]{fontenc}
\usepackage{hyperref}

\usepackage{amssymb,mathtools}
\usepackage{xcolor,float,tikz}
\usetikzlibrary{arrows.meta}
\IfFileExists{TooYoung.sty}{\usepackage{TooYoung}}{}
\numberwithin{equation}{section}

\newtheorem{theorem}{Theorem}[section]

\newtheorem{prop}[theorem]{Proposition}

\theoremstyle{definition}

\colorlet{colorA}{red}
\colorlet{colorB}{blue}
\colorlet{colorC}{red!20!yellow!75!black}%{green!50!black}
\def\lt#1#2{\textcolor{color#1}{\mathrm{#1}_{#2}}}

\begin{document}

\title[Colored tableaux and Kronecker coefficients]{Colored tableaux and Kronecker coefficients}

\author{Peter L. Guo}
\address[Peter L. Guo]{Center for Combinatorics, LPMC, 
Nankai University, Tianjin 300071, P.R. China}
\email{lguo@nankai.edu.cn}

\author{Mingyang Kang}
\address[Mingyang Kang]{Center for Combinatorics, LPMC, 
Nankai University, Tianjin 300071, P.R. China}
\email{1120260002@mail.nankai.edu.cn}

\author{Rui Xiong}
\address[Rui Xiong]{Department of Mathematics, University of Michigan, Ann Arbor, MI 48109}
\email{xiongrui@umich.edu}

\begin{abstract}
For partitions $\lambda, \mu, \nu$ of $n$, the  {Kronecker coefficient} $g(\lambda,\mu,\nu)$ is the multiplicity of the irreducible complex representation of the symmetric group $S_n$ of shape $\nu$ appearing in the tensor product of those of shapes $\lambda$ and $\mu$. In this note, we provide  a combinatorial interpretation for   $g(\lambda,\mu,\nu)$ in terms of certain  colored tableaux of shape $\nu$.
\end{abstract}
\maketitle

\section{Introduction}\label{sec:model}

For a positive integer $n$, let  $S_n$ denote the symmetric group of permutations of $\{1,2,\ldots, n\}$. Throughout, we let  $\lambda,\mu,\nu$ be fixed partitions of   $n$.
The {Kronecker coefficient} $g(\lambda,\mu,\nu)$ is the multiplicity of the irreducible complex representation of  $S_n$ indexed by  $\nu$ appearing in the tensor product of the irreducible representations  indexed by  $\lambda$ and $\mu$.

 The study of $g(\lambda,\mu,\nu)$ dates back
to Murnaghan's work in 1938~\cite{Mur38}. Finding a combinatorial interpretation  for   $g(\lambda,\mu,\nu)$ has long been  a central
open problem in algebraic combinatorics and the representation theory
of $S_n$. See for example Stanley \cite[Problem 10]{Sta00}, Pak \cite[Open Problem 4.1]{Pak18} and
Panova \cite[Open Problem 4.1]{Pan24}. More specifically, following  
  \cite[Open Problem 5.1]{Pan23}, the problem is to
find a family of combinatorial objects
$\mathcal{C}(\lambda,\mu,\nu)$ such that
\[
g(\lambda,\mu,\nu)=|\mathcal{C}(\lambda,\mu,\nu)|.
\]
Despite the long history, progress toward its resolution has been limited.
We refer  to \cite{IP24,Pan24,Pan23} for an excellent overview of some   partial results.

The goal of this note is to provide a family of combinatorial objects, called  ballot colored tableaux,  whose cardinality is equal to $g(\lambda,\mu,\nu)$.  We use colored positive  integers. 
We shall write $\lt A1,\lt A2,\dots$ for the positive integers with  color $1$,   $\lt B1,\lt B2,\dots$ for positive integers with color $2$, and so on. For example, $\lt B3$ represents  the number $3$ with color $2$.  The colored numbers are ordered lexicographically, with the color first,  as follows: 
\[
\lt A1<\lt A2<\cdots<\lt B1<\lt B2<\cdots<\lt C1<\lt C2\cdots
\]

To define a ballot colored tableau,  recall that a word of  positive integers is a  {ballot word} if for every $j\ge1$, its every  initial part   contains at least as many letters $j$ as letters $j+1$. The ballot condition is a  crucial requirement in the tableau interpretation of the classical Littlewood--Richardson coefficients \cite[Chapter 7: Appendix 1]{EC2}.

Let $a=(a_1\geq a_2\geq \cdots)$ be a partition of $n$.
A ballot  colored tableau of shape $\nu$, which has color type  $a$ (also called level $a$) and content  $\mu$,  is a filling $T$ of the Young diagram of $\nu$ with colored numbers, such that
\begin{enumerate}
\item[(D1)] the colored numbers increase weakly along the rows, and strictly down the columns;

\item[(D2)] the color $i$ occurs $a_i$ times, and the number $j$ occurs $\mu_j$ times;

\item[(D3)] the following  {word} of $T$ is a ballot word. Take the colors in the order $\mathrm A,\mathrm B,\mathrm C,\dots$. For each color, read its cells row by row from top to bottom, and each row from right to left. Write down only the numbers, ignoring the colors.
\end{enumerate}
The following is an example with $\mu=\nu=(4,3,1)$, and $a=(3,3,2)$.
$$\Young[1.4pc]{\lt A1 & \lt A1 & \lt B1 & \lt B2\\
               \lt A2 & \lt B2 & \lt C1\\
               \lt C3}
 \quad\longrightarrow\quad
{{112}\quad {212}\quad {13}}$$
The set of such ballot colored  tableaux is denoted   $\mathrm{BCT}_a(\mu, \nu)$.

For ease of exposition, a ballot colored tableau of color type $a$ is also called a ballot colored tableau of level $a$.  
For two partitions  $a$ and $b$ of $n$, the dominance order  $a\trianglerighteq b$ means that $a_1+\dots+a_k\ge b_1+\dots+b_k$ for  $k\geq 1$.
For our purpose,  we need to consider ballot colored tableaux of    levels $a$ with $a\trianglerighteq\lambda$.
List the partitions $a\trianglerighteq\lambda$ in decreasing lexicographic order.
Put the ballot colored tableaux  of $\mathrm{BCT}_a(\mu, \nu)$, where $a\trianglerighteq\lambda$,   from top to bottom according to the levels. Therefore, the top  level includes the tableaux in $\mathrm{BCT}_{(n)}(\mu, \nu)$, while the bottom  level includes the tableaux in $\mathrm{BCT}_{\lambda}(\mu, \nu)$.
For example, for $\lambda=(3,1,1)$,  the levels are indexed by $(5), (4,1), (3,2),  (3,1,1)$ from top to bottom.
In  level $a$, we further put the tableaux in $\mathrm{BCT}_a(\mu, \nu)$ in any linear order from left to right.

We  now describe the family of ballot colored tableaux which can be used to count $g(\lambda,\mu,\nu)$. 
Recall  that for partitions $\rho$ and $a$ of $n$,  the Kostka number $K_{\rho,a}$  is the number of ordinary semistandard tableaux of shape $\rho$ and content  $a$. It is a well-known fact that $K_{\rho,a}>0$ if and only if $\rho\trianglerighteq a$, and that $K_{\rho,\rho}=1$. 

We  partition  the ballot colored tableaux at  each level into  {\it covered} tableaux and {\it circled} tableaux according to the following rule. At the beginning, every  tableau at the top level  $\mathrm{BCT}_{(n)}(\mu, \nu)$ is circled. 
Go through the levels from top to bottom.
At the level $a\neq (n)$,  do the following.
\begin{enumerate}
\item[(M1)] For $\rho$ ranging   from the top level  down to the level immediately above level $a$,  every circled tableau  at level $\rho$ covers $K_{\rho,a}$ tableaux  at level $a$.
Take the circled tableaux  in the order in which they were circled, and always cover the first tableaux at level $a$ that are still free.

\item[(M2)] Circle all tableaux  of level $a$ that are not covered.
\end{enumerate}
Let $\mathrm{CircleBCT}_a(\mu, \nu)$ be the set of circled ballot colored tableaux in  $\mathrm{BCT}_a(\mu, \nu)$.

Our main result can be stated as follows. 

\begin{theorem}\label{thm:main}
For partitions  $\lambda,\mu,\nu$  of $n$, 
\[
g(\lambda,\mu,\nu)=|\mathrm{CircleBCT}_\lambda(\mu, \nu)|.
\]
\end{theorem}

Take $\lambda=(1,1,1)$, and  $\mu=\nu=(2,1)$. So the levels are indexed by partitions $(3)$, $(2,1)$ and $(1,1,1)$.
The Kostka numbers that we need are
\[
K_{(3),(2,1)}=1,\qquad K_{(3),(1,1,1)}=1,\qquad K_{(2,1),(1,1,1)}=2 .
\]
\par\noindent
\begin{minipage}{\linewidth}
In the following diagram, each arrow points from a circled tableau to a tableau it covers.
\begin{center}
\begin{tikzpicture}[
  x=.78cm,y=-.78cm,inner sep=0pt,outer sep=0pt,
  bct flow/.style={line width=.72pt,line cap=round,
                   rounded corners=3pt},
  bct arrow/.style={bct flow,-{Stealth[length=4pt,width=4pt]}},
  bct level/.style={anchor=east,font=\normalsize},
  bct key/.style={anchor=west,font=\small}
]
  \def\BCTcircle#1#2{%
    \draw[fill=white,line width=.88pt] (#1,#2) circle[radius=4.1pt];
    \fill (#1,#2) circle[radius=2.15pt];}
  \def\BCTcross#1#2{%
    \draw[line width=1.12pt,line cap=round]
      (#1-.094,#2-.094) -- (#1+.094,#2+.094)
      (#1-.094,#2+.094) -- (#1+.094,#2-.094);}

  \def\BCTtable#1#2#3#4#5#6#7{%
    \begin{scope}[shift={(#1,#2)}]
      \node at (0,.76)
        {$\Young[1.4pc]{\lt A1 & \lt #3#4\\ \lt #5#6}$};
      #7{.38}{1.14}
    \end{scope}}

  \draw[draw=lightgray,line width=.44pt] (0,-.23) -- (0,7.30)
     (-2.08,1.86) -- (12.14,1.86) (-2.08,4.61) -- (12.14,4.61);
  \node[bct level] at (-.30,.76)  {$(3)$};
  \node[bct level] at (-.30,3.51) {$(2,1)$};
  \node[bct level] at (-.30,6.26) {$(1,1,1)$};
  \BCTcircle{9.60}{.44}  \node[bct key] at (10.00,.44) {circled};
  \BCTcross{9.60}{1.08}  \node[bct key] at (10.00,1.08) {covered};

  \BCTtable{2.49}{0}{A}{1}{A}{2}{\BCTcircle}
  \BCTtable{1.27}{2.75}{A}{1}{B}{2}{\BCTcross}
  \BCTtable{5.69}{2.75}{B}{1}{A}{2}{\BCTcircle}
  \BCTtable{1.27}{5.50}{B}{1}{C}{2}{\BCTcross}
  \BCTtable{4.47}{5.50}{B}{2}{C}{1}{\BCTcross}
  \BCTtable{7.67}{5.50}{C}{1}{B}{2}{\BCTcross}
  \BCTtable{10.87}{5.50}{C}{2}{B}{1}{\BCTcircle}

  \draw[bct arrow] (2.87,1.40) -- (2.87,4.96) -- (1.27,4.96) -- (1.27,5.41);
  \draw[bct arrow] (2.87,2.21) -- (1.27,2.21) -- (1.27,2.66);
  \fill (2.87,2.21) circle[radius=1.3pt];
  \draw[bct flow] (6.07,4.15) -- (6.07,4.96);
  \draw[bct arrow] (6.07,4.96) -- (4.47,4.96) -- (4.47,5.41);
  \draw[bct arrow] (6.07,4.96) -- (7.67,4.96) -- (7.67,5.41);
  \fill (6.07,4.96) circle[radius=1.3pt];
\end{tikzpicture}
\end{center}
There is only one circled tableau at the bottom level, and so  
\[g((1,1,1),(2,1),(2,1))=1.\]
\end{minipage}\par

\section{Proof of  Theorem \ref{thm:main}}\label{sec:proof}

The following proposition is essentially a reformulation of
Stembridge's result~\cite[Proposition~7.1]{Ste14}
via Young's rule. We include a   proof using
symmetric functions for completeness.

\begin{prop}\label{prop:count}
For partitions  $\mu,\nu$ and $a$ of $n$,
\begin{equation}\label{eq:count}
|\mathrm{BCT}_a(\mu, \nu)|=\sum_{\rho\vdash n}g(\rho,\mu,\nu)\,K_{\rho,a}.
\end{equation}
\end{prop}

\begin{proof}
Let $X=(x_1,\dots,x_n)$ and $Y=(y_1,\dots,y_n)$ be two sets of variables.
Let $s_\nu[XY]$ be the Schur polynomial $s_\nu$ in the $n^2$ variables $x_iy_j$.
We compute in two ways the coefficient of $x_1^{a_1}x_2^{a_2}\cdots$ and $s_\mu(Y)$ in $s_\nu[XY]$. 
 
First, notice that  $s_\nu[XY]$ is a weighted  sum over all fillings of $\nu$ with (D1), where the entry $j$ with color $i$ has the weight $x_iy_j$. For example, $A_2$ contributes $x_1y_2$, and $C_1$ contributes $x_3y_1$. 
In each filling,  the cells of color at most $i$ form a Young subdiagram of $\nu$, denoted  $\tau_i$.
So the cells of color $i$ form the skew diagram $\tau_i/\tau_{i-1}$, where $\tau_0=\emptyset$.
Inside this skew diagram, (D1) says that the numbers form an ordinary  semistandard tableau.
Therefore, the coefficient of $x_1^{a_1}x_2^{a_2}\cdots$ in $s_\nu[XY]$ is
\begin{equation}\label{eq:prod}
\sum_{\tau}\ \prod_{i\ge1}s_{\tau_i/\tau_{i-1}}(Y),
\end{equation}
where the sum is over the chains $\tau=(\emptyset=\tau_0\subseteq\tau_1\subseteq\cdots\subseteq \nu)$ that end at $\nu$ and satisfy that the size of  $\tau_i/\tau_{i-1}$ is $a_i$.

Fix such a chain.
Move the skew diagrams $\tau_i/\tau_{i-1}$ apart, so that each one lies strictly below and strictly to the left of the one before it, see the following illustration.
$$\Young[1.4pc]{\lt A1 & \lt A1 & \lt B1 & \lt B2\\
                \lt A2 & \lt B2 & \lt C1\\
                \lt C3}
\quad-\!\!\!-\!\!\!-\!\!\!-\!\!\!-\!\!\!\longrightarrow\quad
\Young[1.4pc]{[] & [] & [] & [] & [] & [] & \lt A1 & \lt A1\\
         [] & [] & [] & [] & [] & [] & \lt A2\\
         [] & [] & [] & [] & \lt B1 & \lt B2\\
         [] & [] & [] & \lt B2\\
         [] & [] & \lt C1\\
         \lt C3}$$
This rearrangement  produces a skew diagram, denoted  $F$.
No two colors share a row or a column, so the product in \eqref{eq:prod} is the skew Schur polynomial $s_F(Y)$.
According to the Littlewood--Richardson rule \cite[Theorem~A1.3.3]{EC2}, the coefficient of $s_\mu(Y)$ in $s_F(Y)$ is the number of semistandard tableaux of shape $F$ with $\mu_j$ entries $j$ such that the following word is a ballot word: the rows are read from top to bottom, and each row from right to left.
In $F$ this word reads the colors one after the other.
So it is the word in (D3).
Hence the coefficient of $s_\mu(Y)$ in \eqref{eq:prod} is $|\mathrm{BCT}_a(\mu, \nu)|$.

Finally, by \cite[(2)]{Ros}, we have
\[
s_\nu[XY]=\sum_{\rho,\eta\vdash n}g(\rho,\eta,\nu)\,s_\rho(X)\,s_\eta(Y).
\]
So the coefficient of $s_\mu(Y)$ in $s_\nu[XY]$ is given by   $\sum_\rho g(\rho,\mu,\nu)\,s_\rho(X)$.
The coefficient of $x_1^{a_1}x_2^{a_2}\cdots$ in $s_\rho(X)$ is $K_{\rho,a}$.
Combining the above yields \eqref{eq:count}.
\end{proof}

We can now give a proof of Theorem \ref{thm:main}. 

\begin{proof}[Proof of Theorem \ref{thm:main}]
We show by induction, from top to bottom, that   $|\mathrm{CircleBCT}_a(\mu, \nu)|=g(a,\mu,\nu)$. The initial condition $g((n),\mu,\nu)=|\mathrm{CircleBCT}_{(n)}(\mu, \nu)|$ follows from  \eqref{eq:count} since $K_{\rho, (n)}=0$ unless $\rho=(n)$, and $K_{(n), (n)}=1$.  

Assume that this is true  for all levels above $a$.
Then the number of  ballot colored tableaux  of level $a$ that have to be covered in (M1) is
\[
\sum_{\rho\triangleright  a}|\mathrm{CircleBCT}_\rho(\mu, \nu)|\,K_{\rho,a}=\sum_{\rho\triangleright  a}g(\rho,\mu,\nu)\,K_{\rho,a}.
\]
In view of  \eqref{eq:count} and $K_{a,a}=1$,  this number is $|\mathrm{BCT}_a(\mu, \nu)|-g(a,\mu,\nu)$. So the number of  circled ballot colored  tableaux of level  \(a\)  is precisely   $g(a,\mu,\nu)$, as desired.
\end{proof}

\subsection*{Acknowledgments}
This work is supported by the National Natural Science Foundation of China (No. 12371329)  and the Fundamental Research Funds for the Central Universities (No. 63263094).

\subsection*{AI disclosure}
Over an extended period of time, we engaged in numerous
discussions with ChatGPT and Claude on the problem of finding
a combinatorial interpretation of the Kronecker coefficients. After reading
Thomas Lam's work on Schubert structure constants \cite{Lam26}, 
we were motivated to pursue a similar
approach. In the ensuing discussions, ChatGPT 6.3 proposed the
main framework. The authors   take full responsibility for this work.


\begin{thebibliography}{EC2}
\footnotesize\setlength{\itemsep}{0pt}\setlength{\parskip}{0pt}

 

 


\bibitem{IP24}
C. Ikenmeyer and G. Panova,
All Kronecker coefficients are reduced Kronecker coefficients,
 {Forum Math. Pi}  {12} (2024), Paper No. e22.

 \bibitem{Lam26}
T. Lam,
A combinatorial rule for Schubert multiplication,
arXiv:2612.22673 (2026).

\bibitem{Mur38}
F.D. Murnaghan,
The analysis of the Kronecker product of irreducible representations
of the symmetric group,
 {Amer. J. Math.}  {60} (1938), no. 3, 761--784.

\bibitem{Pak18}
I. Pak,
Complexity problems in enumerative combinatorics,
expanded version of the 2018 ICM article,
\href{https://arxiv.org/abs/1803.06636}{arXiv:1803.06636}.

\bibitem{Pan24}
G.~Panova,
Complexity and asymptotics of structure constants,
in  {Open Problems in Algebraic Combinatorics},
Proc. Sympos. Pure Math.  {110},
Amer. Math. Soc., Providence, RI, 2024, 61--85.


\bibitem{Pan23}
G. Panova,
Computational complexity in algebraic combinatorics,
in {Current Developments in Mathematics},
International Press, Boston, MA, 2024, 241--280.

\bibitem{Ros} M.H. Rosas,  {The Kronecker product of Schur functions indexed by two-row shapes or hook shapes}, J. Algebraic Combin.  {14} (2001), 153--173.


\bibitem{EC2} R.P. Stanley,  {Enumerative combinatorics, Volume 2}, with an appendix by S. Fomin, Cambridge University Press, 1999.

\bibitem{Sta00}
R.P. Stanley,
Positivity problems and conjectures in algebraic combinatorics,
in  {Mathematics: Frontiers and Perspectives},
Amer. Math. Soc., Providence, RI, 2000, 295--319.

\bibitem{Ste14}
J.R. Stembridge,
Generalized stability of Kronecker coefficients,
preprint, 2014,
\url{https://websites.umich.edu/jrs/papers/kron.pdf}.





\end{thebibliography}
\end{document}